\documentclass[10pt,letterpaper,reqno]{amsart}
\usepackage[margin=1in]{geometry}
\usepackage[T1]{fontenc}
\usepackage{lmodern}
\usepackage{amssymb}
\usepackage{microtype}
\usepackage{xcolor}
\definecolor{BronteRed}{HTML}{A43C3C}
\definecolor{KleinBlue}{HTML}{002FA7}
\usepackage{hyperref}
\hypersetup{
  colorlinks=true,
  linkcolor=BronteRed,
  citecolor=KleinBlue,
  urlcolor=black,
  pdftitle={Termination in codimension three for flips of terminal varieties with difficulty zero},
  pdfauthor={Yunkai Ji},
  pdfkeywords={Termination of flips, terminal singularities, log discrepancies}
}

\newtheorem{theorem}{Theorem}[section]
\newtheorem{corollary}[theorem]{Corollary}
\newtheorem{lemma}[theorem]{Lemma}
\numberwithin{equation}{section}
\newcommand{\Q}{\mathbb{Q}}
\newcommand{\R}{\mathbb{R}}

\newcommand{\V}{\mathcal{V}_3}
\DeclareMathOperator{\codim}{codim}
\DeclareMathOperator{\Exc}{Exc}
\DeclareMathOperator{\Sing}{Sing}
\DeclareMathOperator{\mld}{mld}
\DeclareMathOperator{\Mov}{Mov}
\DeclareMathOperator{\ord}{ord}

\title[Termination in codimension three for flips]
  {Termination in codimension three for flips of terminal varieties with difficulty zero}
\author{Yunkai Ji}
\address{Mathematical Sciences Research Center, Chongqing University of Technology,
  Chongqing 400054, China}
\email{blsm96197@gmail.com}

\begin{document}

\begin{abstract}
We prove that every sequence of $K$-flips starting from a projective
$\Q$-factorial Gorenstein terminal variety of dimension at most $6$
terminates. We impose no Gorenstein assumption on the subsequent
models. More generally, let $X$ be a projective $\Q$-factorial terminal
variety of arbitrary dimension. Suppose that Shokurov's difficulty
$d(X)$ vanishes. Then in any sequence of $K$-flips starting from $X$,
only finitely many steps have a flipping or flipped locus with an
irreducible component of codimension $2$ or $3$.
\end{abstract}

\maketitle

\section{Introduction}

We work over an algebraically closed field of characteristic $0$,
and by the Lefschetz principle we may deal with complex varieties.
For a prime divisor $E$ over $X$ write $Z_X(E)$ for its closed centre
and $A(E,X)$ for its log discrepancy. We identify $E$ with $\ord_E$.
For $X$ terminal, Shokurov's difficulty \cite[Definition~5-1-14]{KMM87}~is
\[
  d(X)=\#\{E\mid E\text{ is exceptional over }X,\ A(E,X)<2\}.
\]

\begin{theorem}\label{thm:main}
Let $X$ be a projective $\Q$-factorial terminal variety of dimension
$n\ge 3$. Suppose that $d(X)=0$. In any sequence of $K$-flips
\[
  X=X_0\dashrightarrow X_1\dashrightarrow X_2\dashrightarrow\cdots,
\]
there are only finitely many $i$ for which the flipping locus on $X_i$
or the flipped locus on $X_{i+1}$ has an irreducible component of
codimension $2$ or $3$. In particular, if $n\le 6$, then the sequence
terminates.
\end{theorem}

\begin{corollary}\label{cor:gor}
Let $X$ be a projective $\Q$-factorial Gorenstein terminal variety of
dimension at most $6$. Then every sequence of $K$-flips starting from
$X$ terminates.
\end{corollary}

\begin{proof}
Let $E$ be a prime divisor exceptional over $X$ and take a resolution
$p\colon W\to X$ carrying $E$. Since $K_X$ is Cartier and $X$ is terminal,
\[
  A(E,X)=1+\operatorname{mult}_E(K_W-p^*K_X)\in 1+\mathbb Z_{>0}.
\]
Thus $d(X)=0$. Apply Theorem~\ref{thm:main} if $\dim X\ge 3$.
There are no flips in dimension at most $2$.
\end{proof}

In \cite[Theorem~5-1-15]{KMM87}, the authors use $d(X_i)$ and the
homology classes of surfaces to prove the termination of flips for
terminal $4$-folds.

Let $C^+$ be a codimension $3$ irreducible component of the flipped
locus in $X_{i+1}$. In Step~2 of the proof we show that $X_{i+1}$
is smooth at $\eta_{C^+}$. Now, blowing up $C^+$ near $\eta_{C^+}$
gives a divisor $E$ with
\[
  A(E,X_i)<A(E,X_{i+1})=3.
\]
By blowing up any centre of codimension $2$ on $X_i$ near its generic
point, we can obtain a divisor of log discrepancy $2$. Thus we only
count the $E$ with $A(E,X_i)<3$ and $\codim_{X_i}Z_{X_i}(E)\ge 3$.

If $\codim_{X_i}Z_{X_i}(E)=2$ and $\codim_{X_{i+1}}Z_{X_{i+1}}(E)\ge3$,
then the flipping locus contains $Z_{X_i}(E)$. We first exclude such flips
by Lemma~\ref{lem:cycles} with $k=n-2$. Thus we compare the triples
\[
  \bigl(\rho_{n-2}(X_i),\,d_3(X_i),\,\rho_{n-3}(X_i)\bigr)
\]
in lexicographic order, where $d_3$ and $\rho_k$ are defined in Sections~2 and~3, respectively.

\medskip
\noindent\textbf{Use of AI.}
GPT-6.3 Astra (OpenAI) assisted in developing and refining the proof.
The author takes full responsibility for the contents of this paper.

\section{Divisors of log discrepancy less than three}

For a terminal variety $X$ put
\[
  \V(X)=\{E\mid \codim_X Z_X(E)\ge 3,\ A(E,X)<3\},
  \qquad d_3(X)=\#\V(X).
\]

\begin{lemma}\label{lem:finite}
For a projective terminal $n$-fold $X$ with $n\ge 3$, $d_3(X)<\infty$
if and only if $d(X)=0$.
\end{lemma}

\begin{proof}
Let $E$ be a prime divisor over $V$ and put $c=\codim_V Z_V(E)$.
If $V$ is smooth at the generic point $\eta$ of $Z_V(E)$, take a regular
system of parameters $x_1,\ldots,x_c$ at $\eta$. Since
$(V,\sum_j (x_j=0))$ is log canonical near $\eta$,
\begin{equation}\label{eq:smooth}
  A(E,V)\ge\sum_{j=1}^c\ord_E(x_j)\ge c.
\end{equation}

Suppose that $d(X)=0$. Take a resolution $p\colon W\to X$ which is an
isomorphism over $X\setminus\Sing X$ and for which $p^{-1}(\Sing X)$
is a divisor. Write $K_W=p^*K_X+\sum_j a_jE_j$ with $E_j$ exceptional
and $a_j\ge 1$. For $E\in\V(X)$, $Z_X(E)\subseteq\Sing X$ by
\eqref{eq:smooth}. Thus $Z_W(E)\subseteq E_j$ for some $j$ and
\[
  3>A(E,X)=A(E,W)+\sum_k a_k\ord_E E_k
       \ge \codim_W Z_W(E)+1.
\]
Hence $Z_W(E)=E_j$, so $E=E_j$.

Conversely, suppose that $d(X)>0$. Take a projective log resolution
$p\colon W\to X$ on which there is an exceptional prime divisor
$E\subseteq W$ with $A(E,X)<2$.
Since $X$ is terminal, it is smooth in codimension $2$.
Thus $\codim_X Z_X(E)\ge 3$ by \eqref{eq:smooth}.
Let $H$ be a general hyperplane section of $E$ such that $H$ is smooth
and no other $p$-exceptional prime divisor contains $H$.
For the exceptional divisor $E_H$ of the blow-up of $W$ along $H$ we have
\[
  Z_X(E_H)=p(H)\subseteq Z_X(E),\qquad
  A(E_H,X)=2+(A(E,X)-1)=A(E,X)+1<3.
\]
As $H=Z_W(E_H)$ varies, we obtain infinitely many $E_H\in\V(X)$.
\end{proof}

\section{Termination of flips}

In Theorem~\ref{thm:main} write the $i$-th flip as $X_i\xrightarrow{f_i}Y_i\xleftarrow{f_i^+}X_{i+1}$
and put $F_i=\Exc(f_i)$ and $G_i=\Exc(f_i^+)$.

\begin{lemma}\label{lem:cycles}
Fix an integer $k\ge0$. If $\dim F_i\le k$ and $\dim G_i<k$ for
$i\gg0$, then $\dim F_i<k$ for $i\gg0$.
\end{lemma}

\begin{proof}
For a projective variety $V$ let $\rho_k(V)$ be the dimension of
the subspace of $H_{2k}(V,\R)$ spanned by the classes of $k$-dimensional
subvarieties. Applying \cite[Lemma~4.4]{HLZ25} to $f_i$ and $f_i^+$ gives
\[
  \rho_k(X_i)\ge\rho_k(Y_i)=\rho_k(X_{i+1})\qquad (i\gg0).
\]
The inequality is strict if $\dim F_i=k$. Thus there are only finitely
many such $i$.
\end{proof}

\begin{proof}[Proof of Theorem~\ref{thm:main}]
Suppose that the sequence is infinite. Put $A_i(E)=A(E,X_i)$ and
$Z_i(E)=Z_{X_i}(E)$. For any prime divisor $E$ over $X$,
$A_{i+1}(E)\ge A_i(E)$ and
\begin{equation}\label{eq:strict}
  A_{i+1}(E)>A_i(E)
  \quad\Longleftrightarrow\quad Z_i(E)\subseteq F_i
  \quad\Longleftrightarrow\quad Z_{i+1}(E)\subseteq G_i
\end{equation}
by \cite[Lemma~1.1]{AHK07}. Since flips are isomorphisms in codimension $1$,
for every $E$ exceptional over $X_i$ we have $A_i(E)\ge A_0(E)\ge 2$.
Thus $d(X_i)=0$ and $d_3(X_i)<\infty$ by Lemma~\ref{lem:finite}.

\smallskip
\noindent\textit{Step 1.}
Suppose that $G_i$ has a component $C^+$ of codimension $2$.
Since $X_{i+1}$ is terminal, it is smooth at $\eta_{C^+}$.
Blowing up $C^+$ near $\eta_{C^+}$ gives a divisor $E$ with
$2\le A_i(E)<A_{i+1}(E)=2$ by \eqref{eq:strict}, a contradiction.
Thus $\dim G_i<n-2$.
Since $\dim F_i\le n-2$, Lemma~\ref{lem:cycles} with $k=n-2$ gives
$\dim F_i\le n-3$ for $i\gg0$.

\smallskip
\noindent\textit{Step 2.}
Discarding finitely many steps, we may assume $\dim F_i\le n-3$.
Take $E\in\V(X_{i+1})$. Then $A_i(E)\le A_{i+1}(E)<3$.
If $\codim_{X_i}Z_i(E)=2$, the generic point of $Z_i(E)$ belongs to
$X_i\setminus F_i\cong X_{i+1}\setminus G_i$.
Thus $\codim_{X_{i+1}}Z_{i+1}(E)=2$, a contradiction.
Hence $\V(X_{i+1})\subseteq\V(X_i)$.

Let $C_1^+,\ldots,C_s^+$ be the components of $G_i$ of codimension $3$.
Fix $1\le j\le s$. If $Z_{i+1}(E)=C_j^+$, then
$A_{i+1}(E)>A_i(E)\ge 2$ by \eqref{eq:strict}. By Lemma~\ref{lem:finite}
only finitely many such $E$ satisfy $A_{i+1}(E)<3$. Hence
\[
  \mld_{\eta_{C_j^+}}(X_{i+1},0)
    =\inf_{Z_{i+1}(E)=C_j^+} A_{i+1}(E)>2.
\]
By taking $n-3$ general hyperplane sections and applying
\cite[Lemma~3.2]{Amb99}, we see that $X_{i+1}$ is smooth at
$\eta_{C_j^+}$. Let $E_j$ be the exceptional divisor of the blow-up of
$X_{i+1}$ along $C_j^+$ near $\eta_{C_j^+}$. By \eqref{eq:strict},
\[
  Z_i(E_j)\subseteq F_i,\qquad A_i(E_j)<A_{i+1}(E_j)=3.
\]
Since $\dim F_i\le n-3$, we have $E_j\in\V(X_i)\setminus\V(X_{i+1})$.
The $E_j$ are distinct as $Z_{i+1}(E_j)=C_j^+$. Thus
\begin{equation}\label{eq:count}
  \V(X_{i+1})\sqcup\{E_1,\ldots,E_s\}\subseteq\V(X_i),
  \qquad d_3(X_{i+1})+s\le d_3(X_i).
\end{equation}

\smallskip
\noindent\textit{Step 3.}
By \eqref{eq:count}, $d_3(X_i)$ is non-increasing, hence constant for
$i\gg0$. Thus $s=0$ and $\dim G_i<n-3$ for $i\gg0$. By Lemma~\ref{lem:cycles} with $k=n-3$,
$\dim F_i<n-3$ for $i\gg0$. This proves the first assertion.
By \cite[Lemma~5-1-17]{KMM87},
\[
  n-1\le\dim F_i+\dim G_i\le 2(n-4),\qquad\text{so } n\ge7. \qedhere
\]
\end{proof}

\section{The case of a movable canonical divisor}

For a $K$-negative divisorial contraction $X\to Y$ with exceptional
divisor $E$, strict increase gives only $A(E,Y)>A(E,X)=1$. Denote by
$\Mov(X)\subseteq N^1(X)_{\R}$ the closed cone generated by the classes
of Cartier divisors $D$ such that $|D|\ne\varnothing$ and $|D|$ has no
fixed components.

\begin{corollary}\label{cor:mov}
Let $X$ be a projective $\Q$-factorial terminal variety of dimension at
most $6$ with $d(X)=0$. Suppose that $[K_X]\in\Mov(X)$. Then every
$K$-MMP starting from $X$ terminates with a minimal model.
\end{corollary}

\begin{proof}
Let $R$ be a $K_X$-negative extremal ray and let $f\colon X\to Y$ be
its contraction. Suppose that $f$ is divisorial or of fibre type.
Let $T$ be the contracted divisor in the first case and $X$ in the second.
For any $D$ as above take $D'\in|D|$ with $T\not\subseteq\operatorname{Supp}D'$.
Since $\dim f(T)<\dim T$, through a general $x\in T\setminus\operatorname{Supp}D'$
there is a curve $C\subseteq f^{-1}(f(x))$. Thus $[C]\in R$ and
$D\cdot C=D'\cdot C\ge 0$. By taking the positive combination and
passing to the limit, we have $K_X\cdot R\geq 0$ and obtain a contradiction.

Let $\phi\colon X\dashrightarrow X^+$ be the flip of $f$ with
$N^1(X)_{\R}\cong N^1(X^+)_{\R}$. Put $D^+=\phi_*D$.
Since $X^+$ is $\Q$-factorial, $mD^+$ is Cartier for $m$ sufficiently
divisible. Strict transform identifies $|mD|$ with $|mD^+|$ and preserves
fixed prime divisors. Hence
$\phi_*\Mov(X)=\Mov(X^+)$ and $[K_{X^+}]=\phi_*[K_X]\in\Mov(X^+)$.

By induction every step is a flip. Theorem~\ref{thm:main} gives termination
if $\dim X\ge3$ and there are no flips if $\dim X\le2$.
If the canonical divisor of the last model were not nef,
\cite[Corollary~1.4.1]{BCHM10} would give another flip.
\end{proof}

\end{document}